\documentclass[11pt,a4paper]{amsart}
\usepackage[utf8]{inputenc}
\usepackage[T1]{fontenc}
\usepackage{amsmath,amssymb,amsthm,enumerate}
\usepackage[margin=2.7cm]{geometry}
\usepackage{lmodern}
\usepackage{microtype}
\usepackage{xcolor}
\usepackage[hidelinks]{hyperref}
\numberwithin{equation}{section}
\newtheorem{lemma}{Lemma}[section]
\newtheorem*{thmA}{Theorem A}
\newtheorem*{corB}{Corollary B}
\newtheorem*{thmC}{Theorem C}
\newtheorem{theorem}[lemma]{Theorem}
\newtheorem{proposition}[lemma]{Proposition}

\newtheorem{defin}[lemma]{Definition}
\theoremstyle{definition}

\newtheorem{remark}[lemma]{Remark}
\newcommand{\F}{\ensuremath{\mathcal F}}
\newcommand{\CC}{\mathbb C}
\newcommand{\PP}{\mathbb P}
\newcommand{\cF}{\mathcal F}
\newcommand{\cG}{\mathcal G}
\newcommand{\cH}{\mathcal H}
\newcommand{\cL}{\mathcal L}
\newcommand{\cW}{\mathcal W}
\newcommand{\cA}{\mathcal A}
\newcommand{\cS}{\mathcal S}
\newcommand{\Leg}{\operatorname{Leg}}
\newcommand{\rk}{\operatorname{rk}}
\newcommand{\Lf}{\Lambda^{\mathrm f}}
\newcommand{\Lp}{\Lambda^{\mathrm p}}
\newcommand{\Ls}{\Lambda^{\mathrm s}}
\newcommand{\eqc}{\equiv}

\begin{document}
\raggedbottom

\title[New exceptional webs of arbitrarily large order]{New exceptional webs of arbitrarily large order and a characterization of pencils of conics}

\date{\today}

\author[M. Falla Luza]{Maycol Falla Luza}
\address[M. Falla Luza]{Instituto de Matem\'atica e Estat\'istica, Universidade Federal Fluminense, Rua Professor Marcos Waldemar de Freitas Reis, s/n, CEP 24210-201\\
Bloco H, Campus do Gragoat\'a - Niter\'oi - RJ, Brasil}
\email{hfalla@id.uff.br}

\author[D. Mar\'in]{David Mar\'in}
\address[D. Mar\'in]{Departament de Matem\`atiques, Universitat Aut\`onoma de Barcelona, Edifici C, 08193 Cerdanyola del Vall\`es, Barcelona, Spain}
\email{david.marin@uab.cat}

\author[J. V. Pereira]{Jorge Vit\'orio Pereira}
\address[J. V. Pereira]{Instituto de Matem\'atica Pura e Aplicada, Estrada Dona Castorina 110, 22460-320 Rio de Janeiro, RJ, Brasil}
\email{jvp@impa.br}



\thanks{The first author was partially supported by FAPERJ --- Programa Cientistas do Nosso Estado, grant no.~E-26/200.126/2026. 
The second author has been partially funded by the Ministry of Science, Innovation and Universities of Spain through the grant PID2024-157757NB-I00, and by the Agency for Management of University and Research Grants of Catalonia through the grant  2025SGR01322. The third author acknowledges financial support from CNPq (PQ grant
\mbox{304690/2023-6} and Projeto Universal \mbox{408687/2023-1},
\emph{Geometria das Equa\c{c}\~oes Diferenciais Alg\'ebricas}),
FAPERJ (grant \mbox{E-26/200.100/2026}) and CAPES--COFECUB
(project Ma1017/24).}

\begin{abstract}
We construct families of exceptional planar webs of arbitrarily large order admitting no
nontrivial local infinitesimal symmetries. They arise from the Legendre transform of the
pencil of conics through four points in general position together with arbitrary reduced
invariant curves. We describe their abelian relations explicitly in terms of elementary
and elliptic functions.
We further show that the maximal-rank property extends to every pencil of conics and establish
a converse. Let $\cF$ be a foliation of degree at least two on the projective plane and
$C$ an irreducible invariant curve of degree at least two whose dual is not contained in
the discriminant of $\Leg(\cF)$. Then $\Leg(C\,\cF)$ has maximal rank if and only if
$\cF$ is defined by a pencil of conics. The proof relies on the local monodromy of
abelian relations around the discriminant.
\end{abstract}
\maketitle

\section{Introduction}\label{s:intro}
A \emph{$k$-web} $\cW=\cW(f_1,\ldots,f_k)$ on $(\CC^2,0)$ is defined by $k$ germs of submersions
whose level sets, the leaves of its $k$ foliations, are pairwise transverse. An \emph{abelian
relation} of $\cW$ is an identity $\sum_i H_i(f_i)\eqc0$, where $\eqc$ means equality modulo
constants; relations are identified through their component differentials $H_i'(f_i)df_i$. They form
a vector space $\cA(\cW)$, whose dimension is the \emph{rank} of $\cW$. By Bol's bound and Abel's
theorem \cite{Bo32,G,PP},
\begin{equation}\label{e:rankbounds}
 \rk\cW\le\binom{k-1}{2},\qquad
 \rk\Leg(C)=h^0(\omega_C)=p_a(C)=\binom{k-1}{2},
\end{equation}
where $\Leg(C)$ is the algebraic $k$-web dual to a reduced, possibly reducible, plane curve $C$ of
degree $k$ (see the description below). A web is \emph{algebrizable} if it is locally equivalent to an algebraic
web, and \emph{exceptional} if it has maximal rank but is not algebrizable.
We write $\pi(k)=\binom{k-1}{2}$ for the bound in \eqref{e:rankbounds}.

Although abelian relations and rank are local notions, the webs studied here are globally
defined on the dual projective plane $\check\PP^2$, as Legendre transforms of curves and
foliations of $\PP^2$. In this situation the abelian relations globalize into a local system
on the complement of the discriminant of the web, and the study of its monodromy yields
valuable information on the abelian relations and on the rank.

Let us briefly recall the Legendre transform \cite{MP,PP}. A point of $\check\PP^2$ is a line
$\ell\subset\PP^2$, and a point $p\in\PP^2$ determines the line $p^\vee\subset\check\PP^2$ formed
by the lines through $p$. If $C\subset\PP^2$ is a reduced curve of degree $d$, a generic line
$\ell$ meets $C$ at $d$ points $c_1,\ldots,c_d$, and $\Leg(C)$ is the $d$-web on $\check\PP^2$
whose leaves through $\ell$ are the lines $c_1^\vee,\ldots,c_d^\vee$. If $\F$ is a foliation of
degree $k$ on $\PP^2$, a generic line $\ell$ is tangent to $\F$ at $k$ points $p_1,\ldots,p_k$,
and $\Leg(\F)$ is the $k$-web on $\check\PP^2$ whose leaf through $\ell$ associated with $p_i$ is
formed by the lines tangent to the leaf of $\F$ through $p_i$; thus the leaves of $\Leg(\F)$ are
the dual curves of the leaves of $\F$. In both cases the leaf associated with a point $p\in\ell$
is tangent to $p^\vee$ at $\ell$. If $C$ is $\F$-invariant, a generic line is not tangent to
$\F$ at a point of $C$, so these $d+k$ points of $\ell$ are distinct and
$\Leg(C\,\F)=\Leg(C)\boxtimes\Leg(\F)$ is a $(d+k)$-web.

There are no exceptional $k$-webs for $k\le4$: a $3$-web of maximal rank is hexagonal, hence
locally parallelizable \cite{Th,Bl}, and $4$-webs of maximal rank are algebrizable
by Lie's theorem on surfaces of double translation, as observed by Howe, see \cite[Introduction]{PP}.
 For $k=5$ Blaschke announced that the same holds, presenting Bol's $5$-web
$\mathcal B_5$ (the superposition of four pencils of lines and a pencil of conics through its
four base points) as a non-algebrizable web of rank~$5$, one short of the bound. In 1936 Bol
found the missing abelian relation, Abel's five-term relation for the dilogarithm:
$\mathcal B_5$ has rank~$6$, so it is exceptional and Blaschke's claim is false \cite{Bo36};
see \cite[Introduction]{PP}.
It remained the only known example for a
long time. In dimension $n\ge3$ no such thing occurs: a codimension-one $k$-web of maximal rank
on $(\CC^n,0)$ with $k\ge2n$ is algebrizable \cite{Tr}.

Until 2006 the known exceptional webs were a few examples of order at most nine and the
one-parameter family of $5$-webs of Pirio and Tr\'epreau \cite{PT}.
In \cite{MPP}, Mar\'in, Pereira and Pirio presented a family of exceptional webs on the
projective plane of arbitrarily large order $k$. Their construction is precisely of the form
$\Leg(C\,\F)=\Leg(C)\boxtimes\Leg(\F)$, where $\F$ is the foliation defined by a global
$\CC^*$-action on $\PP^2$ leaving the curve $C$ invariant. The maximality of the rank comes from
\cite[Theorem~1]{MPP}: if a $k$-web $\cW$ admits a local infinitesimal symmetry $X$ transverse to
$\cW$, then $\rk(\cW\boxtimes\F_X)=\rk\cW+k-1$, where $\F_X$ is the foliation by the orbits of
$X$. Later, Pereira and Pirio classified the exceptional \emph{completely decomposable
quasi-linear} (CDQL) webs on compact complex surfaces, that is, the exceptional superpositions of
foliations by lines and one further, non-linear, foliation \cite{PPcdql}. On $\PP^2$ they
obtained, besides thirteen sporadic examples, four new infinite families of arbitrarily large
order, all of them invariant by the homotheties $(x,y)\mapsto(tx,ty)$.

In \cite[Proposition~6.5.2]{PP}, Pereira and Pirio presented a remarkable exceptional $11$-web 
(without local infinitesimal symmetries)
\[
 \Leg\bigl((x+y-z)(x-y-z)(x-y+z)\,I_{\F^2}\,\F^2\bigr),
\]
associated with the pencil $\F^2$ of conics through $[1:0:0]$, $[0:1:0]$, $[0:0:1]$ and $[1:1:1]$.
It contains
many exceptional subwebs, for instance the $8$-web $\Leg(I_{\F^2}\F^2)$, where $I_{\F^2}$ is the
inflection divisor of $\F^2$, formed by its six invariant lines (see Section~\ref{s:fermat} for explicit equations).
These examples motivate our first main result.

\begin{thmA}
Let $C$ be a reduced $\F^2$-invariant curve of degree $d$. Then the $(d+2)$-web
$\Leg(C\,\F^2)$ has maximal rank:
\[
   \rk \Leg(C\,\F^2)=\binom{d+1}{2}.
\]
It is exceptional exactly when $d\ge4$, or $d=3$ and $C$ is not a triangle whose vertices are
three of the base points of $\F^2$. Moreover, if $d\ge3$, it has no nonzero germ of
infinitesimal automorphism at a generic point.
\end{thmA}

Since $C$ may contain any number of smooth conics of the pencil, Theorem~A provides new families
of exceptional webs of arbitrarily large order; for instance, the union of $n\ge2$ smooth conics
gives an exceptional $2(n+1)$-web. Taking $C$ to be a smooth fibre
together with a line from a singular fibre recovers the elliptic $5$-webs of
Pirio and Tr\'epreau (Remark~\ref{r:PT}). Since these webs admit no local infinitesimal symmetries,
they are not locally equivalent to any member of the infinite families of \cite{MPP} and \cite{PPcdql}.
Moreover, when
$d\ge5$, the web $\Leg(C\,\F^2)$ is not even locally equivalent to the superposition of $d+1$
foliations by straight lines and one further foliation (Proposition~\ref{p:not-cdql}), a class
which contains all the CDQL webs, including the sporadic ones. Theorem~\ref{t:basis} gives an
explicit basis of the space of abelian relations of $\Leg(C\,\F^2)$ modulo the Abel relations of
$C$.

By a \emph{pencil of conics} we always mean a pencil whose general member is a smooth conic.
As shown in Section~\ref{s:conics}, the maximal-rank assertion of Theorem~A extends to all
such pencils by degeneration when the foliation has degree two and by the infinitesimal
symmetry argument of \cite[Theorem~1]{MPP} when it has degree one.

\begin{corB}
Let $\F$ be the foliation defined by a pencil of conics, and let $C$ be a reduced
$\F$-invariant curve of degree $d$. Then the $(d+\deg\F)$-web $\Leg(C\,\F)$ has maximal rank,
and it is exceptional as soon as $d\ge4$.
\end{corB}

A natural question is whether other foliations share this property. Our last main result gives
a negative answer as soon as the foliation has an invariant curve of degree at least two in
general position with respect to its Legendre transform. This hypothesis is automatically
satisfied by the foliation defined by a pencil whose general member is irreducible of degree
at least two: it suffices to take for $C$ a general member, since its dual curve moves with
$C$, whereas the discriminant $\Delta(\Leg\F)$, the locus where branches of $\Leg\F$
coincide, depends only on $\F$.

\begin{thmC}
Let $\F$ be a foliation of degree $k$ on $\PP^2$ possessing an irreducible algebraic
$\F$-invariant curve $C$ of degree $\nu\ge2$ whose dual curve $C^\vee$ is not contained in the
discriminant $\Delta(\Leg\F)$. Then the following assertions are equivalent:
\begin{enumerate}[(a)]
 \item the web $\Leg(\Gamma\,\F)$ has maximal rank for every reduced $\F$-invariant divisor $\Gamma$;
 \item the web $\Leg(C\,\F)$ has maximal rank;
 \item either $k=1$, or $k=2$ and $\F$ is defined by a pencil of conics.
\end{enumerate}
\end{thmC}

The convex foliations of degree two, that is, those whose leaves which are not straight lines
have no inflection points, are, up to automorphism, the three pencils of conics of types
$1+1+1+1$, $2+1+1$ and $3+1$ \cite[Proposition~7.4]{FP}, \cite[Theorem~A]{BM}. Hence, for a
foliation $\F$ of degree two having an invariant curve $C$ as in Theorem~C, the web
$\Leg(C\,\F)$ has maximal rank if and only if $\F$ is convex.

\begin{remark}\label{r:Fd}
The degree two foliation $\F^2$ is the first of the family of Fermat foliations $\F^k=\varphi_{k-1}^*\F^2$, where
$\varphi_j([x:y:z])=[x^j:y^j:z^j]$ and $k=\deg\F^k\ge3$.
For $\F^k$, a general fibre $C$ is irreducible: its strict transform under the standard
quadratic Cremona map is a smooth diagonal curve of degree $k-1$.
By biduality, the duals of these fibres are distinct, so only finitely many can be
components of the fixed discriminant $\Delta(\Leg\F^k)$. Thus Theorem~C applies and
assertion~(b) fails for a general fibre. Assertion~(a) also fails for the degree-four
foliation defined by the Hesse pencil, whose first integral is $(x^3+y^3+z^3)/(xyz)$.
These foliations are reduced convex in the sense of \cite{MP}, so the webs
$\Leg(\Gamma\,\F)$ are flat by \cite{B} even though they do not have maximal rank
for every invariant divisor $\Gamma$.
\end{remark}

\section{The Fermat pencil of conics}\label{s:fermat}
Unless otherwise stated, in this section we work at a generic point of $\check\PP^2$, so all
first integrals and logarithms are local branches.

The \emph{Fermat foliation} $\F^2$ of degree two is the foliation of $\PP^2$ defined in
homogeneous coordinates $[x:y:z]$ by the $1$-form
\[
 x^2\alpha+y^2\beta+z^2\gamma,\qquad
 \alpha=y\,dz-z\,dy,\quad \beta=z\,dx-x\,dz,\quad \gamma=x\,dy-y\,dx .
\]
It defines a pencil of conics through four points in general position, labelled below. Its inflection divisor
$I_{\F^2}$ is formed by the six lines $xyz(x-y)(y-z)(z-x)=0$ joining the base points; thus
$I_{\F^2}$ is reduced and $\F^2$-invariant, that is, $\F^2$ is reduced convex in the sense
of \cite{MP}. Throughout this section $C$ denotes a reduced $\F^2$-invariant curve of degree
$d$, and we write $\cW_C=\Leg(C\,\F^2)$.

\subsection{Tangential coordinates}\label{s:normal}
We parametrize the pencil of conics $\F=\F^2$ by
\[
 C_\mu=\{\mu y(x-z)-x(y-z)=0\},\qquad\mu\in\mathbb P^1,
\]
the level sets of the first integral $x(y-z)/\bigl(y(x-z)\bigr)$; we label its base points by
\[
 b_1=[1:0:0],\quad b_2=[0:0:1],\quad b_3=[1:1:1],\quad b_4=[0:1:0],
\]
and we
set $L_{ij}=\overline{b_ib_j}$ for $1\le i<j\le 4$. The irreducible $\F$-invariant curves are the
smooth members of the pencil and the six lines $L_{ij}$.
The pencil has exactly three singular members, at $\mu=0,1,\infty$, each a pair of the six
lines; the fibres over $\PP^1\setminus\{0,1,\infty\}$ are its smooth conics.
Use homogeneous dual coordinates $[P:Q:H]$, so that a point of the dual plane represents
the line $Px-Hy-Qz=0$ in the original plane. On the chart $H\ne0$, put $p=P/H$, $q=Q/H$;
the corresponding line is $y=px-q$ in the chart $z=1$. Set
\[
 (\ell_1,\ell_2,\ell_3,\ell_4)=(p,q,q+1-p,1).
\]
These are the affine expressions of the homogeneous linear forms
$P,Q,Q+H-P,H$. Their zero sets are the four lines $b_i^\vee$ in the dual plane: by definition,
$b_i^\vee$ parametrizes the original lines passing through $b_i$. In particular,
$\ell_4=1$ on our affine chart, while its homogeneous zero set is the line at infinity $H=0$.
The pencil of lines through $L_{ab}^\vee=b_a^\vee\cap b_b^\vee$ is $\Leg(L_{ab})$; hence
$\varphi_{ab}=\ell_a/\ell_b$ is a first integral of this foliation.

For each singular fibre $C_j=L_{ab}\cup L_{cd}$, let $n_j=L_{ab}\cap L_{cd}$ be its
node. We denote by $\delta_j$ an affine linear equation of $n_j^\vee$, the line in the dual
plane parametrizing the original lines through $n_j$. The three fibres give
\begin{equation}\label{e:singular}
\begin{array}{c|c|c|c}
 j&C_j&n_j&\delta_j(p,q)\\ \hline
 0&L_{13}\cup L_{24}&[0:1:1]&q+1\\
 1&L_{14}\cup L_{23}&[1:1:0]&p-1\\
 \infty&L_{12}\cup L_{34}&[1:0:1]&p-q
\end{array}
\end{equation}
For example, $C_0=\{x(y-z)=0\}$ has node $[0:1:1]$. Substituting this point in
$Px-Hy-Qz=0$ gives $H+Q=0$, or $q+1=0$ in our chart; this is the first row.

The chosen forms satisfy the linear relation $\ell_1+\ell_3=\ell_2+\ell_4$. Rewriting it gives
\begin{equation}\label{e:deltas}
\begin{aligned}
 \delta_0&=\ell_1+\ell_3=\ell_2+\ell_4,\\
 \delta_1&=\ell_1-\ell_4=\ell_2-\ell_3,\\
 \delta_\infty&=\ell_1-\ell_2=\ell_4-\ell_3.
\end{aligned}
\end{equation}
The two expressions in each row are forced: $n_j$ lies on both $L_{ab}$ and $L_{cd}$, so
its dual line belongs to the pencil generated by $\ell_a,\ell_b$ and to the one generated by
$\ell_c,\ell_d$; the coefficients $\pm1$ come from our normalization.

We now introduce the coordinates $t,s$ that separate the foliations of the web.
Put $R_\lambda(t)=t(t-1)(t-\lambda)$ for finite $\lambda$ and $R_\infty(t)=t(t-1)$. We also consider coordinates $z,w$ defined by
\begin{equation}\label{e:zw}
 z=\sqrt t+\sqrt{t-1},\quad w=\sqrt s+\sqrt{s-1};\qquad
 t=\frac{(z+z^{-1})^2}{4},\quad s=\frac{(w+w^{-1})^2}{4},
\end{equation}
the second pair of identities being the inversion of the first.

\begin{lemma}\label{l:normal}
Let $t,s\in\PP^1$ be the parameters of the two smooth conics of $\F$ tangent to a generic line
of $\PP^2$. They are local coordinates on $\check\PP^2$, and for
$g_\lambda=\int dt/\sqrt{R_\lambda(t)}$,
\begin{equation}\label{e:normal}
 \Leg(\cF)=\cW(t,s),\quad
 \Leg(C_\lambda)=\cW(U_\lambda,V_\lambda),\quad
 U_\lambda=g_\lambda(t)+g_\lambda(s),\quad V_\lambda=g_\lambda(t)-g_\lambda(s).
\end{equation}
Moreover,
\begin{equation}\label{e:vieta}
 ts=\left(\frac{\delta_0}{\delta_\infty}\right)^2,\qquad
 (t-1)(s-1)=\left(\frac{\delta_1}{\delta_\infty}\right)^2,\qquad
 (t-s)^2=\frac{16\ell_1\ell_2\ell_3\ell_4}{\delta_\infty^4}.
\end{equation}
\end{lemma}

\begin{proof}
The parameters $t,s$ are determined by tangency: the intersection of the original line with
$C_\mu$ must have a double point.
Substituting $y=px-q$ in $C_\mu$ gives
$(\mu-1)px^2+(q+1-\mu(p+q))x+\mu q=0$. Its discriminant, as a polynomial in $x$, is
\[
 T(\mu)=(p-q)^2\mu^2-2(q^2+q+p-pq)\mu+(q+1)^2.
\]
By definition $t,s$ are the roots of $T$, and its leading coefficient is
$(p-q)^2=\delta_\infty^2$, so $T(\mu)=\delta_\infty^2(\mu-t)(\mu-s)$. Evaluating at $\mu=0,1$ gives
$T(0)=\delta_0^2$, $T(1)=\delta_1^2$, hence the first two identities in \eqref{e:vieta};
the discriminant of $T$ gives the third. The level sets of $t$ are the lines tangent to a fixed
member of the pencil, that is, the leaves of $\Leg(\cF)$, and likewise for $s$; this proves
$\Leg(\cF)=\cW(t,s)$. That $t,s$ are local coordinates follows from the parametrization below.

To identify $\Leg(C_\lambda)$ we use the coordinates $z,w$ introduced in \eqref{e:zw}.
To obtain $p$ and $q$, set
$A=\sqrt{ts}$ and $B=\sqrt{(t-1)(s-1)}$. By \eqref{e:zw}, $2z\sqrt t=z^2+1$ and
$2z\sqrt{t-1}=z^2-1$, and likewise for $w$, so

\[
 A=\frac{(z^2+1)(w^2+1)}{4zw},\qquad
 B=\frac{(z^2-1)(w^2-1)}{4zw},\qquad
 1+A-B=\frac{(z+w)^2}{2zw}.
\]

Now \eqref{e:vieta} reads $\delta_0=A\delta_\infty$ and $\delta_1=B\delta_\infty$, while
\eqref{e:deltas} gives $\delta_\infty-\delta_1+\delta_0=2\ell_4=2$. Substituting,
$\delta_\infty(1+A-B)=2$, which determines $\delta_\infty$; and since $\delta_1=p-1$ and
$\delta_0=q+1$ by \eqref{e:singular}, this gives $p=1+B\delta_\infty$ and
$q=A\delta_\infty-1$:

\begin{equation}\label{e:pq}
 \delta_\infty=p-q=\frac{4zw}{(z+w)^2},\qquad
 p=\left(\frac{zw+1}{z+w}\right)^2,\qquad
 q=\left(\frac{zw-1}{z+w}\right)^2.
\end{equation}

The signs of $A$ and $B$ are those fixed by the branch chosen in \eqref{e:zw}, and
$(z,w)\mapsto(p,q)$ is a local biholomorphism at a generic point.

A fixed point $(x,y)$ of $C_\lambda$ gives the dual line $q=px-y$, of slope $dq/dp=x$.
Replacing $x$ by $dq/dp$ in the intersection equation therefore gives the two directions
of $\Leg(C_\lambda)$:
\[
 \mathcal C_\lambda=(\lambda-1)p\,dq^2+(q+1-\lambda(p+q))dp\,dq+\lambda q\,dp^2=0.
\]
Substituting $p,q$ and their differentials from \eqref{e:pq}, and writing the resulting
coefficients in terms of $t,s$ by \eqref{e:zw}, this is, up to a nonzero factor,
$w^2(s-\lambda)dz^2-z^2(t-\lambda)dw^2=0$. Since \eqref{e:zw} gives
$dt^2/\bigl(t(t-1)\bigr)=4\,dz^2/z^2$ and similarly for $s,w$, this equation is equivalent to
\[
 \frac{dt^2}{R_\lambda(t)}-\frac{ds^2}{R_\lambda(s)}
 =\bigl(dg_\lambda(t)+dg_\lambda(s)\bigr)\bigl(dg_\lambda(t)-dg_\lambda(s)\bigr)
 =dU_\lambda\,dV_\lambda=0,
\]
which proves \eqref{e:normal} for $\lambda\in\CC$.
For $\lambda=\infty$ divide $\mathcal C_\lambda$ by $\lambda$ and let $\lambda\to\infty$. The limit
form is $p\,dq^2-(p+q)dp\,dq+q\,dp^2=(p\,dq-q\,dp)(dq-dp)=0$, whose two factors are the pencils
$\Leg(L_{12})$ and $\Leg(L_{34})$, and the computation above applies with $R_\infty$ in place of
$R_\lambda$.
\end{proof}

For $\lambda=0,1,\infty$ one has $R_\lambda=t^2(t-1)$, $t(t-1)^2$, $t(t-1)$ respectively,
so the primitive $g_\lambda$ of Lemma~\ref{l:normal} is elementary; we fix it to be
\begin{equation}\label{e:elementaryg}
 g_0=2\arctan\sqrt{t-1},\qquad
 g_1=\log\frac{\sqrt t-1}{\sqrt t+1},\qquad
 g_\infty=2\log(\sqrt t+\sqrt{t-1}).
\end{equation}
In the coordinate $z$ of \eqref{e:zw} one has $g_\infty=2\log z$, and the other two are
elementary functions of $z$ as well; see Section~\ref{s:explicit}.
Fix now a reduced invariant curve $C$ of degree $d$ as in Theorem~A, and let $\Lambda$ be
the set of parameters $\lambda$ for which $C_\lambda$ and $C$ have a common component. Write
$\Lambda=\Lf\sqcup\Lp$: a parameter is \emph{full} if $C_\lambda\subset C$, and \emph{partial}
if exactly one of its two line components belongs to $C$. A smooth fibre is irreducible,
so $\Lp\subset\{0,1,\infty\}$. For example, if
$C=C_\alpha\cup L_{13}$ with $\alpha\notin\{0,1,\infty\}$, then $\Lf=\{\alpha\}$ and
$\Lp=\{0\}$.

For $j\in\{0,1,\infty\}$ the two foliations of $\Leg(C_j)$ are the pencils dual to the two
line components of $C_j$, and $U_j,V_j$ tell them apart. For $j=\infty$, $g_\infty=2\log z$
gives $U_\infty=2\log(zw)$ and $V_\infty=2\log(z/w)$, so a function of $zw$ alone is a function
of $U_\infty$, and one of $z/w$ alone a function of $V_\infty$. By \eqref{e:pq},
$\varphi_{12}=p/q=\bigl((zw+1)/(zw-1)\bigr)^2$ and
$\varphi_{34}=q+1-p=\bigl((z-w)/(z+w)\bigr)^2$ are of these two kinds; since $\varphi_{ab}$ is
a first integral of $\Leg(L_{ab})$, so is $U_\infty$ of $\Leg(L_{12})$ and $V_\infty$ of
$\Leg(L_{34})$. The cases $j=0,1$ follow by symmetry. For $j\in\Lp$ only
one component of $C_j$ lies in $C$, so exactly one of $U_j,V_j$ occurs in $\cW_C$; we write it
as $F_j=g_j(t)+\varepsilon_jg_j(s)$, where $\varepsilon_j=+1$ gives $U_j$ and
$\varepsilon_j=-1$ gives $V_j$.
Thus
\begin{equation}\label{e:web}
 \cW_C=\cW(t,s,U_\lambda,V_\lambda\ (\lambda\in\Lf),F_j\ (j\in\Lp)),
 \qquad d=2|\Lf|+|\Lp|.
\end{equation}

\subsection{Abelian relations and rank}\label{s:rank}
The algebraic subweb $\Leg(C)$ already supplies $\binom{d-1}{2}$ Abel relations. We need
\[
 \binom{d+1}{2}-\binom{d-1}{2}=2d-1
\]
further independent relations to reach the rank bound for $\cW_C$.
Project a relation to its two component differentials along $t,s$ and call this map $\pi$.
A relation belongs to its kernel exactly when it involves only the foliations of $\Leg(C)$;
thus $\ker\pi=\cA(\Leg(C))$. It therefore suffices to construct $2d-1$ relations with
independent images under $\pi$. Write $F_\lambda^+=U_\lambda$ and
$F_\lambda^-=V_\lambda$. We already have
\begin{equation}\label{e:elementary}
\begin{aligned}
 (\mathrm L_\lambda^\pm)&:\quad g_\lambda(t)\pm g_\lambda(s)-F_\lambda^\pm=0
       &&(\lambda\in\Lf),\\
 (\mathrm L_j)&:\quad g_j(t)+\varepsilon_jg_j(s)-F_j=0&&(j\in\Lp),\\
 (\mathrm Q_\lambda)&:\quad 2g_\lambda(t)^2+2g_\lambda(s)^2-U_\lambda^2-V_\lambda^2=0
       &&(\lambda\in\Lf).
\end{aligned}
\end{equation}
These give $d+|\Lf|$ relations.
We shall construct the remaining $|\Lambda|-1$
linearly independent abelian relations.

Set
\begin{equation}\label{e:D}
 \mathcal D_\lambda=R_\lambda(t)\partial_t^2
 +\tfrac12R_\lambda'(t)\partial_t.
\end{equation}
Since $u=g_\lambda(t)$ we have $\partial_u=\sqrt{R_\lambda(t)}\partial_t$ and $\partial_u^2=\mathcal D_\lambda$.
For $\lambda\in\PP^1\setminus\{0,1,\infty\}$,
choose any local solution $\Psi_\lambda(t)$ of $\mathcal D_\lambda\Psi_\lambda=-t/2+(1+\lambda)/6$; for the three
remaining parameters put
\begin{equation}\label{e:potentials}
\Psi_0=-\log t,\qquad\Psi_1=-\log(t-1),\qquad\Psi_\infty=0.
\end{equation}
Their images under $\mathcal D_j$, $j=0,1,\infty$, are respectively $-t/2$, $-t/2+1/2$, and $0$.

\begin{defin}
Let $f_1,\ldots,f_r$ be germs of holomorphic functions at a point $p\in\CC^2$. We denote by
$\cS(f_1,\ldots,f_r)$ the vector space of germs at $p$ of the form $\sum_{i=1}^r h_i\circ f_i$, where
each $h_i$ is a germ of holomorphic function of one variable at $f_i(p)$.
\end{defin}
Thus a function belongs to $\cS(f_1,\ldots,f_r)$ when it separates as a sum of functions of the
first integrals $f_1,\ldots,f_r$.

\begin{lemma}\label{l:addition}
For distinct $\lambda,\mu\in\Lambda$ there is an abelian relation $E_{\lambda\mu}$ of
$\cW_C$ such that
\[
 \pi(E_{\lambda\mu})=\bigl(d(\Psi_\lambda-\Psi_\mu)(t),
                              d(\Psi_\lambda-\Psi_\mu)(s)\bigr).
\]
\end{lemma}

\begin{proof}
We work locally and read equalities between logarithms modulo constants. Write
$\cS_\lambda=\cS(U_\lambda,V_\lambda)$ for $\lambda\in\Lf$ and $\cS_j=\cS(F_j)$ for
$j\in\Lp$. For $\lambda\in\Lf$ we define the function $H_\lambda=\log(t-s)$ and for $j\in\Lp$ with chosen component $L_{ab}\subset C_j$, put $H_j=\log\frac{\ell_a\ell_b}{\delta_\infty^2}$.
Setting
$N_\lambda=H_\lambda+\Psi_\lambda(t)+\Psi_\lambda(s)$, we will prove that
\begin{enumerate}[(i)]
\item
$N_\lambda\in\cS_\lambda$ for
every $\lambda\in\Lambda$,
\item $H_\lambda-H_\mu\in\cS_\lambda+\cS_\mu$ for all
$\lambda,\mu\in\Lambda$.
\end{enumerate}
Let us prove assertion (i).
Consider first $\lambda$ full. If $\lambda$ is finite we have the
elementary identity
\begin{equation}\label{e:potentialidentity}
 (\mathcal D_\lambda^{(t)}-\mathcal D_\lambda^{(s)})\log(t-s)
 =\frac{R_\lambda(s)-R_\lambda(t)}{(t-s)^2}
  +\frac{R_\lambda'(t)+R_\lambda'(s)}{2(t-s)}=\frac{t-s}{2}.
\end{equation}
Since $\mathcal D_\lambda\Psi_\lambda(t)=-t/2+\mathrm{const}$ for every finite $\lambda$
(including $0,1$ by~\eqref{e:potentials}), equation~\eqref{e:potentialidentity} gives
\[
 (\mathcal D_\lambda^{(t)}-\mathcal D_\lambda^{(s)})N_\lambda
 =\frac{t-s}{2}+(\mathcal D_\lambda\Psi_\lambda)(t)
 -(\mathcal D_\lambda\Psi_\lambda)(s)=0.
\]
In the coordinates $U_\lambda=u+v$, $V_\lambda=u-v$, where $u=g_\lambda(t)$ and
$v=g_\lambda(s)$, the operator on the left is
$\partial_u^2-\partial_v^2=4\partial_{U_\lambda}\partial_{V_\lambda}$, so
$N_\lambda\in\cS_\lambda$. For $\lambda=\infty$ both terms vanish and the conclusion is the
same.

For a partial parameter $j$ with chosen component $L_{ab}\subset C_j$, we have
\[
 N_j=H_j+\Psi_j(t)+\Psi_j(s)\eqc\log\frac{\ell_a\ell_b}{\delta_j^2},
\]
since $\Psi_j(t)+\Psi_j(s)\eqc-2\log(\delta_j/\delta_\infty)$ by \eqref{e:vieta}. Writing
$\delta_j=\alpha\ell_a+\beta\ell_b$ by \eqref{e:deltas},
\[
 N_j\eqc\log\frac{\varphi_{ab}}{(\alpha\varphi_{ab}+\beta)^2}
\]
is a function of the first integral $\varphi_{ab}$ of $\Leg(L_{ab})$ alone, hence of $F_j$,
so $N_j\in\cS_j$. This settles the first condition.

For the second assertion we begin by proving that
$\log(\ell_r/\ell_{r'})\in\cS_\lambda$ for $r\ne r'$ and $\lambda\in\Lf$. Suppose first that
$C_\lambda$ is smooth, and fix a rational parametrization of it in
which the parameters $a_1,\ldots,a_4$ of the base points are finite. Let $x_1,x_2$ be the
parameters of the two intersections with a variable line. Restricted to the parametrization,
the equation of that line is a quadratic polynomial $\kappa(x-x_1)(x-x_2)$; its value at $a_r$
is $\ell_r$ up to a nonzero multiplicative constant, and $\kappa$ cancels in the ratio:
\begin{equation}\label{e:ratio}
 \frac{\ell_r}{\ell_{r'}}=c_{rr'}\,
   \frac{(x_1-a_r)(x_2-a_r)}{(x_1-a_{r'})(x_2-a_{r'})},\qquad c_{rr'}\ne0\ \text{constant}.
\end{equation}
Its logarithm is a function of $x_1$ plus a function of $x_2$, and $x_1,x_2$ are first
integrals of the two foliations of $\Leg(C_\lambda)$: indeed, the leaf through a line
$\ell$ of each of these foliations consists of the lines through one of the two points of
$\ell\cap C_\lambda$, and the parameter of that point is constant along it. If instead
$C_\lambda=L_{ab}\cup L_{cd}$, write $\delta_\lambda=\alpha\ell_a+\beta\ell_b
=\gamma\ell_c+\eta\ell_d$ by \eqref{e:deltas}. Then $\ell_a/\delta_\lambda$ and
$\ell_b/\delta_\lambda$ depend only on $\varphi_{ab}$, and $\ell_c/\delta_\lambda$ and
$\ell_d/\delta_\lambda$ only on $\varphi_{cd}$, so
\[
 \log\frac{\ell_r}{\ell_{r'}}
  =\log\frac{\ell_r}{\delta_\lambda}-\log\frac{\ell_{r'}}{\delta_\lambda}\in\cS_\lambda .
\]

The differences of the $H$ now follow. For two full parameters the difference is zero.
For $\lambda$ full and $j$ partial with $C_j=L_{ab}\cup L_{cd}$, the third identity of
\eqref{e:vieta} gives $\log(t-s)\eqc\frac12\log(\ell_a\ell_b\ell_c\ell_d/\delta_\infty^4)$,
whence
\[
 H_\lambda-H_j\eqc\tfrac12\log\frac{\ell_c\ell_d}{\ell_a\ell_b}\in\cS_\lambda
\]
because $\log(\ell_r/\ell_{r'})\in\cS_\lambda$. Finally, two partial fibres have chosen lines $L_{ab},L_{ac}$ sharing
one base point, and
\[
 H_j-H_k=\log\frac{\ell_b}{\ell_c}
   =\log\frac{\ell_b}{\ell_a}-\log\frac{\ell_c}{\ell_a}\in\cS_j+\cS_k,
\]
since $\varphi_{ab}$ and $\varphi_{ac}$ integrate the two chosen components.
Both conditions hold. The identity
\begin{equation}\label{e:E}
(\Psi_\lambda-\Psi_\mu)(t)+(\Psi_\lambda-\Psi_\mu)(s) -\bigl[N_\lambda-N_\mu-(H_\lambda-H_\mu)\bigr]
 =0
\end{equation}
holds by the definition of $N_\lambda$ and $N_\mu$. Writing $N_\lambda$, $N_\mu$ and
$H_\lambda-H_\mu$ as sums of functions of the first integrals of $\Leg(C)$, as (i) and (ii) allow,
it becomes the required relation: the two first terms depend only on $t$ and $s$, respectively,
and the bracket separates along the foliations of $\Leg(C)$.
\end{proof}

\begin{lemma}\label{l:independence}
For any finite set $\Ls\subset\CC\setminus\{0,1\}$, the following germs of holomorphic functions at a generic point of $\CC$
are linearly independent:
\[
 1;\quad g_\lambda,g_\lambda^2\ (\lambda\in\Ls\cup\{0,1,\infty\});\quad
 \Psi_\lambda\ (\lambda\in\Ls\cup\{0,1\}).
\]
\end{lemma}

\begin{proof}
The parameters in $\Ls$ can be distinguished by their branch points: only the functions
indexed by $\kappa$ can branch at $t=\kappa$. We first use this to eliminate their
coefficients, and then compare the elementary logarithms attached to $0,1,\infty$.
Suppose $\sum_{\lambda\in\Ls}(a_\lambda g_\lambda+b_\lambda g_\lambda^2+
c_\lambda\Psi_\lambda)+e\eqc0$, where $e$ contains the terms indexed by $0,1,\infty$.
Fix $\kappa\in\Ls$ and set $y=(a_\kappa g_\kappa+b_\kappa g_\kappa^2+
c_\kappa\Psi_\kappa)'$. Then
\begin{equation}\label{e:y}
 R_\kappa y'+\tfrac12R_\kappa'y
   =2b_\kappa+c_\kappa\bigl((1+\kappa)/6-t/2\bigr)=:P_\kappa(t).
\end{equation}
All branches of the other differentiated terms are holomorphic at $\kappa$, so every branch
of $y$ is holomorphic there. Any two branches of $y$ differ by $K/\sqrt{R_\kappa}$ for some $K\in\CC$; continuing
both along the same path to $\kappa$ forces $K=0$.
Hence $y$ is single-valued on $\CC\setminus\{0,1\}$.
Now, rewriting \eqref{e:y} as  $(\sqrt{R_\kappa}y)'=P_\kappa/\sqrt{R_\kappa}$ and working near $t_0\in\{0,1\}$ any solution $y$ is the sum of a holomorphic function at $t_0$ plus $K/\sqrt{R_\kappa}$; single-valuedness excludes the latter term. Hence $y$ is an entire function. Since $\deg P_\kappa\le1$ gives $y=O(t^{-1})$, it must vanish by Liouville's theorem.
Equation~\eqref{e:y}
gives $c_\kappa=b_\kappa=0$, and then $a_\kappa=0$.

For the remaining terms put $t=(z+z^{-1})^2/4$, so that $2\sqrt t=z+z^{-1}$ and
$2\sqrt{t-1}=z-z^{-1}$ by \eqref{e:zw}. Modulo additive constants, \eqref{e:elementaryg} becomes
\[
 g_\infty=2\log z,\qquad
 g_1=2\log\frac{z-1}{z+1},\qquad
 g_0=-2i\log\frac{z-i}{z+i}.
\]
Near $z=0,1,i$ exactly one of $g_\infty,g_1,g_0$ has a logarithmic singularity, so its
square cannot be cancelled by the remaining terms; this eliminates
$g_\infty^2,g_1^2,g_0^2$. For the linear terms, $t=(z-i)^2(z+i)^2/(4z^2)$ and
$t-1=(z-1)^2(z+1)^2/(4z^2)$, so modulo additive constants $g_\infty,g_1,g_0,\Psi_0=-\log t,\Psi_1=-\log(t-1)$ have, in
the basis $\log z,\log(z-1),\log(z+1),\log(z-i),\log(z+i)$, the coordinate vectors
\[
 (2,0,0,0,0),\ (0,2,-2,0,0),\ (0,0,0,-2i,2i),\ (2,0,0,-2,-2),\ (2,-2,-2,0,0),
\]
which are independent. Hence all remaining coefficients vanish.
\end{proof}

\begin{theorem}\label{t:basis}
Assume $d\ge1$ and fix $\lambda_0\in\Lambda$. The classes of relations in
\eqref{e:elementary} and
the relations $E_{\lambda_0\mu}$ of Lemma~\ref{l:addition} for $\mu\in\Lambda\setminus\{\lambda_0\}$ form a basis of
$\cA(\cW_C)/\cA(\Leg(C))$. In particular,
\[
 \cA(\cW_C)=\cA(\Leg(C))\oplus\mathcal L\oplus\mathcal Q\oplus\mathcal E_{\lambda_0},
 \qquad
 \mathcal E_{\lambda_0}=\operatorname{span}\{E_{\lambda_0\mu}:\mu\ne\lambda_0\}.
\]
Here $\mathcal L$ and $\mathcal Q$ are the spans of the linear and quadratic relations
in \eqref{e:elementary}, respectively. Their dimensions are
$\dim\mathcal L=d$, $\dim\mathcal Q=|\Lf|$, and $\dim\mathcal E_{\lambda_0}=|\Lambda|-1$.
\end{theorem}

\begin{proof}
Consider a linear dependence among the projected relations:
\[
\sum_{\lambda\in\Lf}a_\lambda^+\pi(L_\lambda^+)+a_\lambda^-\pi(L_\lambda^-)+b_\lambda\pi(Q_\lambda)+\sum_{j\in\Lp}a_j\pi(L_j)+\sum_{\lambda\in\Lambda\setminus\{\lambda_0\}}c_\lambda \pi(E_{\lambda_0\lambda})= (0,0).
\]
Its first component is the differential of a linear combination $G(t)$ of the functions
$g_\lambda$, $g_\lambda^2$ and $\Psi_\lambda$, and it vanishes exactly when $G$ is constant. Applying
Lemma~\ref{l:independence} to $G$ kills the quadratic coefficients and the coefficients of the partial
linear relations; for each full parameter it gives $a_\lambda^++a_\lambda^-=0$.
The addition terms have the form $\sum_{\lambda\in\Lambda}w_\lambda\Psi_\lambda$ with
$\sum w_\lambda=0$. Independence gives $w_\lambda=0$ for $\lambda\ne\infty$, and the sum
condition gives $w_\infty=0$ as well. Thus all addition coefficients vanish. The second
component now gives $a_\lambda^+-a_\lambda^-=0$.
The projections are therefore independent, and their number is
\[
 d+|\Lf|+|\Lambda|-1=2d-1.
\]
Together with the $\binom{d-1}{2}$ Abel relations of $\Leg(C)$, the relations in
\eqref{e:elementary} and the $E_{\lambda_0\mu}$ attain the bound \eqref{e:rankbounds}. Hence they
form a basis, and $\cW_C$ has maximal rank.
\end{proof}

When $\Lambda=\Lf$, that is, when $C$ is the union of the fibres $C_{\lambda_1},\ldots,C_{\lambda_n}$ for
distinct $\lambda_1,\ldots,\lambda_n\in\PP^1$, each $\cA(\Leg(C_{\lambda_i}\cF))$ is spanned by
$L_{\lambda_i}^\pm$ and $Q_{\lambda_i}$, and the theorem specializes to
\begin{equation}\label{e:corollary}
 \cA(\cW_C)=\cA(\Leg(C))\oplus
 \bigoplus_{i=1}^n\cA(\Leg(C_{\lambda_i}\cF))\oplus
 \bigoplus_{i=2}^n\CC E_{\lambda_1\lambda_i},
 \qquad C=\bigcup_i C_{\lambda_i}.
\end{equation}
Thus the $2(n+1)$-web $\cW(t,s,U_{\lambda_i},V_{\lambda_i})$ has maximal rank.

\subsection{Exceptionality and local symmetries}\label{s:exceptional}

\begin{lemma}\label{l:projective-rigidity}
Let $N(x,y,y')$ be cubic in $y'$ with coefficients holomorphic in $(x,y)$. If four pairwise
transverse foliations by straight lines solve $y''=N(x,y,y')$, then $N\equiv0$. Consequently:
\begin{enumerate}
\item[\textup{(i)}] if a linearizable web has four foliations by straight lines in given affine
coordinates, then all its foliations have straight leaves in those coordinates;
\item[\textup{(ii)}] a germ of biholomorphism between open subsets of $\PP^2$ sending four
pairwise transverse foliations by straight lines to foliations by straight lines is the
restriction of a projective transformation.
\end{enumerate}
\end{lemma}

\begin{proof}
In affine coordinates in which none of the four foliations is vertical, the four slopes are
distinct at each point and annihilate the cubic $N$, so its four
coefficients vanish \cite{H93,PP}. In (i) a linearization carries $y''=0$ to an equation of this
form, which the four given foliations solve; hence it is $y''=0$ and every leaf of the web is
already straight. In (ii) the pullback of the straight-line equation of the target has this
form and is solved by the four source foliations, so the germ sends local straight lines to
straight lines and the fundamental theorem of projective geometry applies. This last statement
is the uniqueness of linearization of a linear $4$-web, \cite[Corollary~6.1.9]{PP}.
\end{proof}

\begin{proposition}\label{p:not-cdql}
If $d\ge5$, the web $\cW_C$ is not locally equivalent to the superposition of $d+1$ foliations
by straight lines and one further foliation. In particular it is not locally equivalent to an
exceptional CDQL web of \cite{PPcdql}.
\end{proposition}

\begin{proof}[Proof of Proposition~\ref{p:not-cdql}]
At most one of the $d$ rectilinear foliations of $\Leg(C)$ can be sent to the further
foliation, so at least $d-1\ge4$ go to rectilinear ones and
Lemma~\ref{l:projective-rigidity}(ii) makes the equivalence projective. A projective
transformation sends each of the two conic foliations of $\Leg(\cF)$ to a foliation by conics,
so the target would have at least two non-rectilinear foliations.
\end{proof}

\begin{lemma}\label{l:basepoints}
A projective transformation of the dual plane preserving $\Leg(\cF)$ on an open set permutes
the four lines $b_i^\vee$, and a continuous family of such transformations starting at the
identity is constant.
\end{lemma}

\begin{proof}
The image of a leaf arc determines the irreducible conic containing it, so the transformation
preserves the family $\{C_\mu^\vee\}$ globally. By duality the corresponding transformation of
the plane preserves the pencil $\{C_\mu\}$, two distinct members of which generate it, and
therefore permutes the four base points. A projective transformation fixing four points in
general position is the identity, so the stabilizer is finite and a continuous family through
the identity fixes each base point and is constant.
\end{proof}

\begin{proposition}\label{p:no-symmetries}
If $d\ge3$, the web $\cW_C$ has no nonzero germ of holomorphic infinitesimal automorphism at a
generic point. Consequently its exceptional members are not locally equivalent to the webs
constructed from infinitesimal automorphisms in \cite{MPP}.
\end{proposition}

\begin{proposition}\label{p:algebrizable}
The web $\cW_C$ is algebrizable if and only if $d\le2$, or $d=3$ and $C$ is a triangle whose
vertices are three of the base points of $\F^2$.
\end{proposition}

\begin{proof}[Proofs of Propositions~\ref{p:no-symmetries} and~\ref{p:algebrizable}]
Both rest on the same case analysis of $C$ and, within each case, on the same computation.
Throughout,
$X$ denotes a germ of infinitesimal automorphism of $\cW_C$ and $\phi_\tau$ its local flow; for
small $\tau$ the flow preserves each foliation individually, because the induced permutation is
continuous in $\tau$ and trivial at $\tau=0$.

\smallskip
\noindent\emph{Degree at most two.} For $d=0$ every $2$-web is locally equivalent to the dual of two lines.
For $d=1,2$, Theorem~\ref{t:basis} gives three or four foliations and
maximal rank: a $3$-web of rank $1$ is hexagonal, hence locally parallelizable, and a $4$-web of
rank $3$ is algebrizable by the classical theorem on maximal-rank $4$-webs \cite{PP}. The degree
hypothesis of Proposition~\ref{p:no-symmetries} is sharp here: for $C=C_\lambda$,
\eqref{e:normal} identifies $\cW_C$ with $\cW(u,v,u+v,u-v)$, whose infinitesimal automorphisms
form the three-dimensional space $\{(au+b)\partial_u+(av+c)\partial_v:a,b,c\in\CC\}$.

\smallskip
\noindent\emph{Degree at least four.} The $d\ge4$ foliations of $\Leg(C)$ have straight leaves
in the affine dual coordinates while those of $\Leg(\cF)$ are conics, so
Lemma~\ref{l:projective-rigidity}(i) shows that $\cW_C$ is not linearizable, hence not
algebrizable. The same four foliations make $\phi_\tau$ projective by
Lemma~\ref{l:projective-rigidity}(ii), and Lemma~\ref{l:basepoints} then gives
$\phi_\tau=\mathrm{id}$ and $X=0$.

\smallskip
\noindent\emph{Cubics containing a full fibre.} Here $C=C_\lambda\cup L$ with $L$ a component of
a singular fibre other than $C_\lambda$. Permuting the base points we may assume
$L\subset C_\infty$, so that $\lambda\ne\infty$; the fibre $C_\lambda$ may itself be singular,
that is $\lambda\in\{0,1\}$. In the coordinates $u=g_\lambda(t)$, $v=g_\lambda(s)$ the four
foliations of $\Leg(C_\lambda\cF)$ are parallel and
\[
 \cW_C=\cW(u,v,u+v,u-v,F),\qquad F=\gamma(u)+\varepsilon\widetilde\gamma(v),
 \qquad \varepsilon=\pm1,
\]
where $\gamma,\widetilde\gamma$ are the two branches of $g_\infty\circ g_\lambda^{-1}$. Both
arguments rest on the single computation
\begin{equation}\label{e:gamma}
 \gamma'(u)^2=\frac{R_\lambda(t)}{R_\infty(t)}=t-\lambda,\qquad
 \frac{\gamma''(u)}{\gamma'(u)}=\frac{\sqrt{R_\lambda(t)}}{2(t-\lambda)} .
\end{equation}
Preserving $u$ and $v$ gives $X=A(u)\partial_u+B(v)\partial_v$, and preserving $u+v$ gives
$A'(u)=B'(v)=a$, so that
\begin{equation}\label{e:affine-field}
 X=(au+b)\partial_u+(av+c)\partial_v .
\end{equation}
Preserving $F$ means $X(F)=h(F)$; a mixed derivative in $u,v$ gives $h''=0$, so
$h(z)=kz+\ell$, and differentiating in $u$,
\begin{equation}\label{e:symmetry-condition}
 (au+b)\frac{\gamma''(u)}{\gamma'(u)}=k-a=:K_0 .
\end{equation}
By \eqref{e:gamma} this reads $a\,g_\lambda(t)+b=2K_0(t-\lambda)/\sqrt{R_\lambda(t)}$, and
differentiating in $t$,
\begin{equation}\label{e:symmetry-rational}
 a=K_0\left(-1+\frac{\lambda}{t}+\frac{\lambda-1}{t-1}\right).
\end{equation}
The bracket is never constant: its residues at $t=0$ and $t=1$ are $\lambda$ and $\lambda-1$,
which do not vanish simultaneously. Hence $K_0=a=0$, then $b=0$ by
\eqref{e:symmetry-condition}, and $c=0$ by the same identity in $v$. This covers
$\lambda\in\{0,1\}$, hence also the three-line configurations containing a full fibre.

To prove Proposition~\ref{p:algebrizable} in this case, suppose that $\cW_C=\cW(u,v,u+v,u-v,F)$ were algebrizable,
hence linearizable. The four foliations $u,v,u+v,u-v$ already have straight leaves in the
coordinates $(u,v)$, so Lemma~\ref{l:projective-rigidity}(i) forces the levels of $F$ to be
straight lines in these same coordinates.
Writing a level as $v=v(u)$ and eliminating $v'$ between
$\gamma'(u)+\varepsilon\widetilde\gamma'(v)v'=0$ and its derivative with $v''=0$,
\[
 \frac{\gamma''(u)}{\gamma'(u)^2}
 +\varepsilon\frac{\widetilde\gamma''(v)}{\widetilde\gamma'(v)^2}=0
\]
on an open set of $(u,v)$; since its two summands depend only on $u$ and on $v$, both are
constant.
But \eqref{e:gamma} gives
\[
 \left(\frac{\gamma''(u)}{\gamma'(u)^2}\right)^2
 =\frac{R_\lambda(t)}{4(t-\lambda)^3}
 =\frac{t(t-1)}{4(t-\lambda)^2},
\]
which is nonconstant for every finite $\lambda$, including $0$ and $1$. This contradiction
proves that $\cW_C$ is not linearizable, hence not algebrizable.

\smallskip
\noindent\emph{Stars.} A cubic with no full fibre consists of three lines from different
singular fibres, and is a star (concurrent lines) or a triangle. Up to symmetry a star is
$L_{12}\cup L_{23}\cup L_{24}$, three lines through $b_2$; the three foliations of $\Leg(C)$ are
then the pencils centred at the collinear points $L_{12}^\vee,L_{23}^\vee,L_{24}^\vee$ of
$b_2^\vee$, of slopes $q/p$, $q/(p-1)$ and $0$.

Put $P=dq/dp$. The two remaining slopes satisfy
\[
 F(P)=(p^2-p)P^2-2pqP+q^2+q=0,\qquad
 q''=\frac{P(P-1)}{2p\bigl((p-1)P-q\bigr)} .
\]
Were the web linearizable, pulling back $y''=0$ by the linearizing change of coordinates
would give an equation $q''=N(p,q,P)$ with $N$ cubic in $P$ and coefficients depending only on
$(p,q)$ \cite{H93,PP}, solved by all five foliations. Here $N$ vanishes at the three pencil
slopes, so it is $cP(P-q/p)\bigl(P-q/(p-1)\bigr)$ with $c=c(p,q)$.
On $F(P)=0$ the required coefficient is
\begin{equation}\label{e:star}
 c=\frac{q''}{P(P-q/p)\bigl(P-q/(p-1)\bigr)}=\frac{p-1}{2q\bigl((p-1)P-q\bigr)},
\end{equation}
the last equality because $\bigl((p-1)P-q\bigr)(pP-q)-q(P-1)=F(P)$. At a generic point $p\ne1$
and $q\ne0$, and the two roots of $F$ are distinct since
$\operatorname{disc}F=4pq(q+1-p)=4\ell_1\ell_2\ell_3\ne0$. Thus \eqref{e:star} takes different
values at the two roots, no such $c$ exists, and a star is not linearizable.

Sending $b_2^\vee$ to infinity makes the three pencils parallel foliations, which can be written
$\cW(u,v,u+v)$. As above $X=(au+b)\partial_u+(av+c)\partial_v$, so $\phi_\tau$ is affine, hence
projective, and Lemma~\ref{l:basepoints} gives $X=0$.

\smallskip
\noindent\emph{Triangles.} Let $C=L_{ab}\cup L_{ac}\cup L_{bc}$.
Up to a permutation of the base points we may assume that $C=L_{12}\cup L_{14}\cup L_{24}$, whose
vertices are $b_1,b_2,b_4$; in the coordinates of Section~\ref{s:normal} this is $C=\{xyz=0\}$, and
$\cF$ is the Fermat foliation $\F^2$ defined by $x^2\alpha+y^2\beta+z^2\gamma$. Let
$[\check x:\check y:\check z]$ be the dual homogeneous coordinates and let
$\check\alpha,\check\beta,\check\gamma$ be the corresponding $1$-forms. The three pencils of
$\Leg(C)$ are $\check\alpha\check\beta\check\gamma=0$, and $\Leg(\F^2)$ is defined by
$\check\alpha^2\check x+\check\beta^2\check y+\check\gamma^2\check z=0$
\cite[\S3]{MP}, so that
\[
 \cW_C=\bigl[\check\alpha\check\beta\check\gamma\,
   (\check\alpha^2\check x+\check\beta^2\check y+\check\gamma^2\check z)\bigr].
\]
The rational map $h_2([\check x:\check y:\check z])=[\check x^2:\check y^2:\check z^2]$ satisfies
$h_2^*\check\alpha=2\check y\check z\,\check\alpha$, $h_2^*\check\beta=2\check x\check z\,\check\beta$
and $h_2^*\check\gamma=2\check x\check y\,\check\gamma$, hence (see \cite[Proposition~5.2]{MP})
\[
 h_2^*\bigl(\check\alpha\check\beta\check\gamma\,
   (\check\alpha^2\check x+\check\beta^2\check y+\check\gamma^2\check z)\bigr)
 =32\,(\check x\check y\check z)^4\,\check\alpha\check\beta\check\gamma\,
   (\check\alpha^2+\check\beta^2+\check\gamma^2).
\]
The right-hand side defines the algebraic web $\Leg\bigl(xyz(x^2+y^2+z^2)\bigr)$, formed by the three
pencils through the vertices of the coordinate triangle and the $2$-web of tangent lines to the
conic $K=\{\check x^2+\check y^2+\check z^2=0\}$. Since $h_2$ is a local biholomorphism off the
coordinate triangle, $\cW_C$ is algebrizable.

Let now $X$ be a germ of infinitesimal automorphism of $\cW_C$ at a generic point, and let
$\bar X=h_2^*X$ be its pullback near a preimage of that point off the coordinate triangle,
where $h_2$ is a local biholomorphism. The flow of $\bar X$ preserves each of the five foliations of
$\Leg\bigl(xyz(x^2+y^2+z^2)\bigr)$, which have straight leaves, so it consists of projective
transformations by Lemma~\ref{l:projective-rigidity}(ii). Preserving the three pencils, these
transformations fix their centres, hence are diagonal, $\operatorname{diag}(a_1,a_2,a_3)$; preserving the
tangent lines to $K$, they preserve $K$, which forces $a_1^2=a_2^2=a_3^2$. The group of such
transformations is finite, so the flow is trivial, $\bar X=0$ and $X=0$. This concludes the proofs
of Propositions~\ref{p:no-symmetries} and~\ref{p:algebrizable}.
\end{proof}

\begin{proof}[Proof of Theorem~A]
Theorem~\ref{t:basis} gives the rank. Proposition~\ref{p:algebrizable} determines
exceptionality, and Proposition~\ref{p:no-symmetries} gives the symmetry assertion.
\end{proof}

\subsection{Explicit forms and examples}\label{s:explicit}
Let $\lambda\in\PP^1\setminus\{0,1,\infty\}$. The affine change of variable $t=4x+(1+\lambda)/3$
puts the elliptic curve $y^2=R_\lambda(t)$ in Weierstrass form:
\[
 R_\lambda\Bigl(4x+\frac{1+\lambda}{3}\Bigr)=16\,\bigl(4x^3-g_2x-g_3\bigr),\qquad
 g_2=\frac{\lambda^2-\lambda+1}{12},\quad g_3=\frac{(\lambda+1)(2\lambda-1)(\lambda-2)}{432}.
\]
Let $L_\lambda$ be the lattice with invariants $g_2,g_3$ (its discriminant does not vanish since
$\lambda\ne0,1$), and let $\wp(\,\cdot\,;L_\lambda)$ and $\sigma_\lambda$ be its Weierstrass $\wp$
and $\sigma$ functions, so that $(\sigma_\lambda'/\sigma_\lambda)'=-\wp(\,\cdot\,;L_\lambda)$. Then
$\wp_\lambda=4\wp(\,\cdot\,;L_\lambda)+(1+\lambda)/3$ satisfies
$(\wp_\lambda')^2=R_\lambda(\wp_\lambda)$, and we choose $g_\lambda$ as a local inverse of
$\wp_\lambda$, which is compatible with $g_\lambda'=1/\sqrt{R_\lambda}$. Since
$\mathcal D_\lambda=\partial_u^2$ in the variable $u=g_\lambda(t)$, the function
$\Psi_\lambda=2\log\sigma_\lambda\circ g_\lambda$ satisfies
\[
 \mathcal D_\lambda\Psi_\lambda(t)=-2\wp(u;L_\lambda)
 =-\frac{\wp_\lambda(u)}{2}+\frac{1+\lambda}{6}=-\frac t2+\frac{1+\lambda}{6},
\]
which is its defining equation. As a function of $v$, $\wp(v;L_\lambda)-\wp(u;L_\lambda)$ is an
elliptic function with simple zeros at $v\equiv\pm u$ and a double pole at $v\equiv0$; writing it
as a quotient of products of translates of $\sigma_\lambda$, as every elliptic function can be
written \cite[Ch.~XX]{WW}, and normalizing at $v=0$, one obtains
\[
 \wp(v;L_\lambda)-\wp(u;L_\lambda)
  =\frac{\sigma_\lambda(u+v)\,\sigma_\lambda(u-v)}{\sigma_\lambda(u)^2\,\sigma_\lambda(v)^2}.
\]
For $u=g_\lambda(t)$ and $v=g_\lambda(s)$ the left-hand side equals $(s-t)/4$, so this identity reads
\begin{equation}\label{e:sigma}
 \frac{\sigma_\lambda(U_\lambda)\sigma_\lambda(V_\lambda)}
      {\sigma_\lambda(g_\lambda(t))^2\sigma_\lambda(g_\lambda(s))^2}
       =\frac{s-t}{4}.
\end{equation}
Equating \eqref{e:sigma} for two such parameters gives $E_{\lambda\mu}$.

As an illustration, we exhibit a basis of $\cA(\cW_C)$ when $C=C_{\lambda_1}\cup C_{\lambda_2}$ with
$\lambda_1\ne\lambda_2$ in $\CC\setminus\{0,1\}$. Write $g_i=g_{\lambda_i}$, $\sigma_i=\sigma_{\lambda_i}$,
$U_i=g_i(t)+g_i(s)$ and $V_i=g_i(t)-g_i(s)$, so that $\cW_C=\cW(t,s,U_1,V_1,U_2,V_2)$. Let
$\omega_i\in\frac12L_{\lambda_i}$ be the half-period with $\wp_{\lambda_i}(\omega_i)=\lambda_i$, and put
\[
 \tau_i^+=\wp_{\lambda_i}\Bigl(\frac{U_i}{2}-\omega_i\Bigr),\qquad
 \tau_i^-=\wp_{\lambda_i}\Bigl(\frac{V_i}{2}\Bigr).
\]
These are the coordinates of the two points of $\ell\cap C_{\lambda_i}$ in an affine coordinate of
$C_{\lambda_i}\simeq\PP^1$ in which the base points have coordinates in $\{0,1,\lambda_i,\infty\}$.
Adding a period to the determination of $g_i$ at one of the two points $t,s$ permutes these four
values by a double transposition, and all such permutations occur; we choose the determinations of
$g_1,g_2$ so that $b_4,b_3,b_2,b_1$ have coordinates $0,1,\lambda_i,\infty$ for both $i=1,2$. Then \eqref{e:ratio} gives, with nonzero constants $c_i,c_i',c_i''$,
\[
 \tau_i^+\tau_i^-=c_i\,\frac{\ell_4}{\ell_1},\qquad
 (\tau_i^+-1)(\tau_i^--1)=c_i'\,\frac{\ell_3}{\ell_1},\qquad
 (\tau_i^+-\lambda_i)(\tau_i^--\lambda_i)=c_i''\,\frac{\ell_2}{\ell_1},
\]
which yield the three Abel relations $A_0,A_1,A_\lambda$ below. The fourth relation
$E_{\lambda_1\lambda_2}$ is obtained by taking the logarithm of the quotient of
\eqref{e:sigma} for $\lambda_1$ and $\lambda_2$. We list the components in the order
$(t,s,U_1,V_1,U_2,V_2)$.
\begingroup
\begin{align*}
A_0&=\bigl(0,0,\log\tau_1^+,\log\tau_1^-,-\log\tau_2^+,-\log\tau_2^-\bigr),\\
A_1&=\bigl(0,0,\log(\tau_1^+-1),\log(\tau_1^--1),-\log(\tau_2^+-1),-\log(\tau_2^--1)\bigr),\\
A_\lambda&=\bigl(0,0,\log(\tau_1^+-\lambda_1),\log(\tau_1^--\lambda_1),
   -\log(\tau_2^+-\lambda_2),-\log(\tau_2^--\lambda_2)\bigr),\\
E_{\lambda_1\lambda_2}&=\Bigl(2\log\frac{\sigma_1(g_1(t))}{\sigma_2(g_2(t))},\,
   2\log\frac{\sigma_1(g_1(s))}{\sigma_2(g_2(s))},\,
   -\log\sigma_1(U_1),-\log\sigma_1(V_1),\log\sigma_2(U_2),\log\sigma_2(V_2)\Bigr).
\end{align*}
\endgroup
Together with the six relations $L_{\lambda_i}^{\pm},Q_{\lambda_i}$ ($i=1,2$) from
\eqref{e:elementary}, these four relations form a basis of $\cA(\cW_C)$.

For unions of lines all the relations are elementary. In the coordinates of \eqref{e:zw}, put
\[
 m_\infty(z)=z,\qquad m_1(z)=\frac{z-1}{z+1},\qquad m_0(z)=\frac{z-i}{z+i}.
\]
Then
\[
 \Leg(C_j)=\cW\bigl(m_j(z)m_j(w),m_j(z)/m_j(w)\bigr),\qquad j=0,1,\infty.
\]
In particular, the union of all six lines, $C=I_{\F^2}$, gives the exceptional
octahedral $8$-web
\[
\cW_C= \cW\bigl(z,w,m_j(z)m_j(w),m_j(z)/m_j(w):j=0,1,\infty\bigr)
\]
of rank $21$, whose space of abelian relations has the form~\eqref{e:corollary}
with $\{\lambda_1,\lambda_2,\lambda_3\}=\{0,1,\infty\}$.
By Theorem~A, every subweb $\cW_{C'}$ with $C'\subset C$ has maximal rank, and it is
exceptional unless $\deg C'\le2$ or $C'$ is one of the four triangles. This gives $38$ exceptional
webs: the $22$ webs $\cW_{C'}$ with $\deg C'\ge4$, including $\cW_C$ itself, and $16$ with
$\deg C'=3$, namely the $12$ cubics containing a singular fibre and the $4$ stars. In the coordinates
$\xi=\tfrac12\log z$, $\eta=\tfrac12\log w$ the $8$-web $\cW_C$ reads
\[
 \cW\bigl(\xi,\ \eta,\ \xi\pm\eta,\ \arctan\tanh\xi\pm\arctan\tanh\eta,\
   \log\tanh\xi\pm\log\tanh\eta\bigr).
\]

\begin{remark}\label{r:PT}
Let $\operatorname{sn}_\kappa$ denote Jacobi's elliptic function of modulus
$\kappa$, and let $C=C_\lambda\cup L$ with $C_\lambda$ smooth and $L\subset C_\infty$.
Then $\wp_\lambda(u)=\operatorname{sn}_{\sqrt\lambda}(u/2)^{-2}$ and
\[
 \bigl(\sqrt{\wp_\lambda(u)}+\sqrt{\wp_\lambda(u)-1}\,\bigr)^{-1}
 =\sqrt r\,\operatorname{sn}_r\Bigl(\frac{u}{4\sqrt r}\Bigr),\qquad
 r=\bigl(\sqrt\lambda+\sqrt{\lambda-1}\bigr)^2 .
\]
Since $F_\infty=g_\infty(t)+\varepsilon_\infty g_\infty(s)$ with
$g_\infty=2\log(\sqrt t+\sqrt{t-1})$, the substitution $(u,v)=4\sqrt r\,(x,y)$
shows that $\cW_C$ is equivalent to
$\cW\bigl(x,y,x+y,x-y,\operatorname{sn}_r(x)\operatorname{sn}_r(y)^{\varepsilon_\infty}\bigr)$,
and translating $y$ by $iK'(r)$ turns $\operatorname{sn}_r(y)^{-1}$ into a multiple
of $\operatorname{sn}_r(y)$, where $K'(r)=K(\sqrt{1-r^2})$ is the complete elliptic
integral of the first kind at the complementary modulus. These are the exceptional $5$-webs of Pirio and
Tr\'epreau \cite{PT}, and Theorem~A gives them a projective origin.
Conversely, every modulus $r\ne0,\pm1$ occurs by taking
$\lambda=(r+1)^2/(4r)$ and choosing the square roots accordingly.
For $\lambda\in\{0,1\}$ the same computation gives $r^2=1$ and
$\operatorname{sn}_r=\tanh$.
\end{remark}

\section{Pencils of conics}\label{s:conics}

In this section we prove Corollary~B. Recall that a pencil of conics is always assumed to have a
smooth general member.

\begin{remark}\label{r:singular-general}
The assumption is harmless: if the general member is singular, the pencil has either a fixed
line or a base point at which every member splits into two lines, and in both cases its first
integral is a function of a ratio of two linear forms; the leaves are then the lines through a
point, so the foliation has degree zero and its Legendre transform is not a web.
\end{remark}

By the classification of pencils of conics in Abdallah, Emsalem and Iarrobino
\cite[\S~3.1, Table~2, cases~(a)--(e)]{AEI},
there are exactly five projective equivalence classes of pencils of conics with smooth
general member. Table~\ref{tab:pencils} lists representatives in coordinates adapted to
our purposes. The invariant lines and the degrees of the corresponding foliations follow
by direct computation.
\par

\begin{table}[ht]
\[
\begin{array}{c|c|c|c}
 \text{type} & \text{first integral} & \text{invariant lines} & \text{degree}\\
 \hline
 1+1+1+1 & \dfrac{x(y-z)}{y(x-z)} & x,\ y,\ z,\ x-y,\ y-z,\ x-z & 2\\[2ex]
 2+1+1 & \dfrac{xy}{z(y-x)} & x,\ y,\ z,\ x-y & 2\\[2ex]
 3+1 & \dfrac{x^2+yz}{xy} & x,\ y & 2\\[2ex]
 2+2 & \dfrac{yz}{x^2} & x,\ y,\ z & 1\\[2ex]
 4 & \dfrac{y^2-xz}{z^2} & z & 1
\end{array}
\]
\caption{Normal forms of the pencils of conics. The invariant lines are given by their
equations.}\label{tab:pencils}
\end{table}

The normal forms of types $2+1+1$ and $3+1$ are adapted to the coordinates of
Section~\ref{s:fermat}: their base points lie among the base points $b_1=[1:0:0]$, $b_2=[0:0:1]$, $b_4=[0:1:0]$ of $\F^2$, and
the next lemma exhibits them as limits of pencils of type $1+1+1+1$ in which the colliding base
points move along fixed invariant lines.

\begin{lemma}\label{l:degenerations}
Consider the foliations defined by the following first integrals, with $t,s\in\CC$.
\begin{enumerate}[(i)]
\item $\F_t$ with $f_t=y(x-tz)/\bigl(z(y-x)\bigr)$ and limit $\F_0$ of type $2+1+1$.
\item $\cG_s$ with $g_s=(x^2+yz-sxz)/\bigl(y(x+sz)\bigr)$ and limit $\cG_0$ of type $3+1$.
\end{enumerate}
Both families have degree two, are projectively equivalent to $\F^2$ for nonzero parameter,
and preserve every invariant line of their respective limits.
\end{lemma}

\begin{proof}
The limits are those of Table~\ref{tab:pencils}. For $t\ne0$, the change
$\varphi_t([x:y:z])=[x:y:tz]$ gives $\F_t=\varphi_t^*\F^2$. For $s\ne0$, the base points
$[0:0:1]$, $[0:1:0]$, $[s:0:1]$ and $[-s:-2s^2:1]$ of $\cG_s$ are in general position.
For nonzero parameters the singular fibres, with their values in brackets, are
\[
\begin{array}{c|ccc}
 f_t & y(x-tz)\ [0] & x(y-tz)\ [-t] & z(y-x)\ [\infty] \\
 g_s & y(x+sz)\ [\infty] & x(sx-y-s^2z)\ [1/s] & (2sx-y)(x-sz)\ [1/(2s)] .
\end{array}
\]
These exhaust the three singular fibres of each pencil and
contain all the invariant lines of the corresponding limit.
\end{proof}

\begin{lemma}\label{l:semicontinuity}
Let $(\F_t)_{t\in(\CC,0)}$ be a family of foliations of degree $k$ on $\PP^2$, defined by
homogeneous $1$-forms with coprime coefficients depending holomorphically on $t$, and let
$(C_t)_{t\in(\CC,0)}$ be a family of reduced curves of degree $d$, defined by equations depending
holomorphically on $t$, such that $C_t$ is $\F_t$-invariant for every $t$. If
$\Leg(C_t\,\F_t)$ has maximal rank for every $t\neq0$, then $\Leg(C_0\,\F_0)$ has maximal rank.
\end{lemma}

\begin{proof}
Choose a general line $\ell_0=\{y=p_0x-q_0\}$ so that its $d$ intersections with $C_0$
and its $k$ tangencies with $\F_0$ are simple and pairwise distinct.
For a nearby line $y=px-q$, restricting an equation of $C_t$ and a defining $1$-form
of $\F_t$ to the line gives the intersection and tangency equations in $x$, respectively.
Their coefficients depend holomorphically on $(p,q,t)$. Since all roots are simple at
$(p_0,q_0,0)$, the implicit function theorem gives distinct holomorphic roots
$\xi_i(p,q,t)$ near this point. Thus the directions $dq=\xi_i\,dp$ define a holomorphic
family of regular $(d+k)$-webs on a fixed neighbourhood of $[\ell_0]$ for small $t$.
The conclusion follows from
the closedness of the maximal-rank locus \cite[Theorem~11.1]{PPcdql}.
\end{proof}

\begin{lemma}\label{l:degree-one}
Let $\F$ be a foliation of degree one on $\PP^2$, and let $\Gamma$ be a reduced $\F$-invariant curve
of degree $d\ge1$. Then the $(d+1)$-web $\Leg(\Gamma\,\F)$ has maximal rank $\binom d2$.
\end{lemma}
\begin{proof}
We follow \cite[\S~4.2]{MPP}, where the vector field generates a
$\CC^*$-action; the argument only uses \cite[Theorem~1]{MPP}. Since $\F$ has degree one, it is induced by
a projective vector field $X$ whose flow preserves $\Gamma$. The dual vector field $\check X$
therefore preserves $\Leg(\Gamma)$ and generates $\Leg(\F)$, since the dual action sends tangent
lines of each orbit to tangent lines of the same orbit. Moreover, $\check X$ is generically
transverse to $\Leg(\Gamma)$ by the invariance of $\Gamma$. Hence \cite[Theorem~1]{MPP} gives
\[
 \rk\Leg(\Gamma\,\F)=\binom{d-1}{2}+d-1=\binom d2.\qedhere
\]
\end{proof}

\begin{proof}[Proof of Corollary~B]
A projective transformation of $\PP^2$ induces one of $\check\PP^2$ which sends $\Leg(C\,\F)$ to
the Legendre transform of the transformed pair $(C,\F)$, so the rank and the exceptionality of
these webs are projective invariants. By Table~\ref{tab:pencils} we may therefore assume that
$\F$ is one of the normal forms of Table~\ref{tab:pencils}.

\emph{Type $1+1+1+1$.} Here $\F=\F^2$, and Theorem~A applies.

\emph{Types $2+2$ and $4$.} Here $\deg\F=1$, and Lemma~\ref{l:degree-one} applies.

\emph{Types $2+1+1$ and $3+1$.} Denote the corresponding family in
Lemma~\ref{l:degenerations} by $\F_t$, with $\F_0=\F$, and write $C_\lambda(t)$ for
the member of its pencil with parameter $\lambda$. Every irreducible $\F$-invariant
curve is a component of a fibre, so we may write
\[
 C=L\cup\bigcup_{j=1}^n C_{\lambda_j}(0),
 \qquad C_t=L\cup\bigcup_{j=1}^n C_{\lambda_j}(t),
\]
where $L$ is a possibly empty union of invariant lines and the $C_{\lambda_j}(0)$
are distinct smooth conics ($n\ge0$). By Lemma~\ref{l:degenerations}, the lines of $L$
remain invariant. Since smoothness is open and the parameters are distinct, the chosen
conics remain smooth and distinct for small $t$. Thus $C_t$ is a holomorphic family of
reduced $\F_t$-invariant curves of degree $d$. For $t\ne0$, $\F_t$ is projectively
equivalent to $\F^2$, so Theorem~A gives maximal rank for $\Leg(C_t\,\F_t)$.
Lemma~\ref{l:semicontinuity} gives the same conclusion at $t=0$.

\emph{Exceptionality.} Assume $d\ge4$. The $d$ foliations of $\Leg(C)$ have straight leaves in the
affine coordinates of $\check\PP^2$ and are pairwise transverse at a generic point, while the
leaves of $\Leg(\F)$ are the dual curves of the smooth conics of the pencil, which are smooth
conics. By Lemma~\ref{l:projective-rigidity}(i), the web $\Leg(C\,\F)$ is not linearizable, hence
not algebrizable; since it has maximal rank, it is exceptional.

\end{proof}

\section{Proof of the classification theorem}\label{s:classification}

The implication (a)$\Rightarrow$(b) in Theorem~C is immediate. The implication
(c)$\Rightarrow$(a) follows from Lemma~\ref{l:degree-one} and Corollary~B.

It remains to prove (b)$\Rightarrow$(c). Under the hypotheses of Theorem~C, assume
that $k\ge2$ and that $\cW_C=\Leg(C)\boxtimes\Leg(\cF)$ has maximal rank. Write
$N=\nu+k$ for its order and $D=C^\vee$. 
In Section~\ref{s:fold} we show that, near a
general point of $D$, maximal rank yields a hexagonal $3$-subweb on the double cover
branched along $D$, whose abelian relation changes sign under the local monodromy.
Section~\ref{s:monodromy} describes the global monodromy of the branches of $\cW_C$.
Combining both, we show that $C$ is a conic (Section~\ref{s:proof-general}), and then
that $k=2$ and that $\cF$ is defined by a pencil of conics containing $C$
(Section~\ref{s:conic-rigidity}).

\subsection{The envelope fold}\label{s:fold}

At a general point of $D$ the web $\cW_C$ ramifies, and there the double direction of the
algebraic web $\Leg(C)$ is tangent to the branch divisor, because $D$ is the envelope of the lines
$p^\vee$ with $p\in C$. We first give the rank estimate for that configuration, and then check
that it is the configuration of $\cW_C$ (Lemma~\ref{l:local-config}).

Let $U$ be a neighbourhood of the origin with coordinates $(\sigma,w)$, let $D=\{w=0\}$ and
consider the double cover and its deck involution
\[
  q:\tilde U\longrightarrow U,\quad q(\sigma,s)=(\sigma,s^2),\qquad T(\sigma,s)=(\sigma,-s),
\]
writing $E=\{s=0\}$ and $p=(0,0)\in\tilde U$. Suppose that an $N$-web $\cW$ on $U$, with
$N=r+3$, is the superposition of the following factors:
\begin{enumerate}
 \item[(1)] an \emph{ordinary envelope fold}, that is, a $2$-web whose saturated pullback by $q$
  is the superposition of the two regular foliations with first integrals $X_\pm=\sigma\pm s$;
 \item[(2)] a regular foliation having $D$ as a leaf, with first integral $v=w\,a(\sigma,w)$,
  where $a_0=a(0,0)\neq0$;
 \item[(3)] $r$ regular foliations transverse to $D$, with first integrals
  $u_i=\sigma+b_i(\sigma)w+O(w^2)$ whose directions $\beta_i=b_i(0)$ are pairwise distinct.
\end{enumerate}
The normalization $u_i|_D=\sigma$ in (3) uses the transversality. Upstairs the saturated lift of
the foliation in (2) has the regular first integral
\[
  t=s\sqrt{a(\sigma,s^2)},\qquad t^2=q^*v,\qquad t\circ T=-t,
\]
so that the $3$-web $\cH=\cW(X_+,X_-,t)$ is regular at $p$. After shrinking $U$, the web
$\cW$ is regular on $U\setminus D$: the directions of the fold are close to $\partial_\sigma$ but
differ from it by terms of order $\sqrt{w}$, while the foliation in (2) has slope $O(w)$ and those in (3)
are transverse to $D$ with pairwise distinct directions. We write
$\widetilde u_i=q^*u_i$ and $\widetilde v=q^*v=t^2$; all ranks refer to the regular locus.

\begin{lemma}[Local fold lemma]\label{t:fold}
Under these hypotheses, if $\rk\cW=\pi(N)$ then $\cH$ is hexagonal, and its abelian relation,
unique up to a scalar, changes sign under the monodromy around $D$.
\end{lemma}

\begin{proof}
Let $\cA$ be the space of abelian relations of $\cW$ at a point of
$U\setminus D$, and let $M$ be the monodromy of a positive meridian of $D$;
since $U\setminus D$ retracts onto a circle, $M$ does not depend on the
meridian. Put $x_\pm=\sigma\pm\sqrt w$ for a choice of $\sqrt w$ at the
base point, and write the fold and transverse components of a relation as
$h_\pm(x_\pm)\,dx_\pm$ and $h_i(u_i)\,du_i$.

\emph{Step 1: $M-I$ kills the transverse components.} After shrinking $U$,
the leaf of $\{u_i=\mathrm{const}\}$ through the base point is a disc
meeting $D$ transversely at one point.
A small loop in this disc around that point is a meridian along which $u_i$
is constant, so continuation along it leaves $h_i(u_i)\,du_i$ unchanged.
Hence every element of $(M-I)\cA$ has components only along the fold and
the foliation~(2): it is an abelian relation of this $3$-web,
and its pullback by $q$ is an abelian relation of $\cH$.

\emph{Step 2: $\dim\cA^M\le\pi(N)-1$.} Let $\alpha\in\cA$ be $M$-invariant,
so that $\alpha$ is single valued on $U\setminus D$. Each leaf of
$\{u_i=\mathrm{const}\}$ in $U$, minus its point on $D$, is connected,
so $h_i$ is holomorphic on the disc $u_i(U)$. For either sign, use
$(X_\pm,s)$ as coordinates on the double cover and take $|X_\pm|<\delta$,
$0<|s|<\delta$, with the same small $\delta$ for both signs. The coefficient of
$dX_\pm$ in the corresponding component of $q^*\alpha$ is holomorphic and
constant on each connected punctured disc $X_\pm=z$. Evaluating it at a fixed
$s\ne0$ thus gives a holomorphic function $h_\pm(z)$ on $|z|<\delta$.
Since $T$ exchanges the two components and $X_+\circ T=X_-$, we have
$h_+(z)=h_-(z)$ throughout this disc.
The sum of the
two fold primitives is even in $\sqrt w$, hence holomorphic in
$(\sigma,w)$. The remaining form along $v$ is minus the differential of this
sum and of the transverse primitives, so it is a closed holomorphic form
proportional to $dv$, with a holomorphic primitive $G(v)$.
With all primitives normalized to vanish at zero, the relation reads
\[
 H(x_+)+H(x_-)+\sum_i H_i(u_i)+G(v)=0.
\]
By the chain rule, $2\partial_w+4w\partial_w^2$ applied to $H(x_\pm)$ gives
$H''(x_\pm)$, as does $\partial_\sigma^2$. Thus $\mathcal L=\partial_\sigma^2-
2\partial_w-4w\partial_w^2$ gives
\begin{equation}\label{e:fold-wave}
 \sum_i\mathcal L\bigl(H_i(u_i)\bigr)+\mathcal L\bigl(G(v)\bigr)=0.
\end{equation}

Filter $\cA^M$ by
\[
 F^j\cA^M=\{\alpha\in\cA^M: H_i(z)=O(z^{j+1})\text{ for all }i,\ G(z)=O(z^j)\},
 \qquad j\ge0.
\]
The filtration is separated: if $\alpha$ lies in every $F^j\cA^M$, then all $H_i$ and $G$
vanish identically, and the relation restricted to $w=0$ reads
$2H(\sigma)+\sum_i H_i(\sigma)=0$, so $H$ vanishes as well. Since $G(0)=0$,
the linear coefficients of the $H_i$ determine the class in $F^0\cA^M/F^1\cA^M$,
of dimension at most $r$. For $j\ge1$, a class in $F^j\cA^M/F^{j+1}\cA^M$ is
determined by the coefficients $c_i$ of $z^{j+1}$ in $H_i$ and $c$ of $z^j$ in $G$.
Grading by total degree in $(\sigma,w)$, the homogeneous part of degree $j-1$
of~\eqref{e:fold-wave} gives
\[
 j(j+1)\sum_i c_i(\sigma+\beta_i w)^{j-1}
 -2j(2j-1)c a_0^j w^{j-1}=0.
\]
Indeed, only $\partial_\sigma^2$ contributes at that degree for $H_i(u_i)$.
For $G(v)$, every term is divisible by $w^j$ before differentiation, so only
the $w$-derivatives of its leading term $c a_0^j w^j$ contribute.
The $r+1$ linear forms $\sigma+\beta_i w$ and $w$ are pairwise nonproportional,
because the $\beta_i$ are distinct, and their $(j-1)$-st powers therefore span a space
of dimension $\min(j,r+1)$ by Vandermonde.
Hence $\dim F^j\cA^M/F^{j+1}\cA^M\le\max(r+1-j,0)$. By separatedness $F^{r+1}\cA^M=0$,
and summing gives $\dim\cA^M\le r+\binom{r+1}{2}=\pi(N)-1$.

\emph{Step 3: conclusion.} If $\cH$ were not hexagonal, it would have no
nonzero abelian relation. Then $M=I$ by Step~1, and
$\dim\cA=\dim\cA^M\le\pi(N)-1$ by Step~2, contradicting
$\rk\cW=\pi(N)$. So $\cH$ is hexagonal; let $\rho$ span its abelian relations
near $p$. The deck involution $T$ preserves $\cH$ and fixes $p$, so
$T^*\rho=\pm\rho$. If $T^*\rho=\rho$, then $\rho$
reads $\phi(X_+)+\phi(X_-)+\psi(t)=0$ with $\phi$ and $\psi$ holomorphic.
On $\{s=0\}$ we have $X_+=X_-=\sigma$ and $t=0$, so
$2\phi(\sigma)+\psi(0)=0$: $\phi$ is constant, hence so is
$\psi$, and $\rho=0$. Therefore $T^*\rho=-\rho$, that is, the relation of
$\cH$ changes sign under the monodromy around $D$.
\end{proof}

\begin{lemma}\label{l:local-config}
Let $[\ell]$ be a general point of $D$, so that $\ell=T_{p_0}C$ for a general point $p_0$ of $C$.
Near $[\ell]$, the two branches $\cL_1,\cL_2$ of $\Leg(C)$ attached to the points of $\ell\cap C$
near $p_0$ form an ordinary envelope fold along $D$; the branch $\cH_1$ of $\Leg(\cF)$ attached to
$p_0$ is a regular foliation having $D$ as a leaf; and the remaining $\nu-2$ branches of $\Leg(C)$
and $k-1$ branches of $\Leg(\cF)$ are regular foliations transverse to $D$, with pairwise distinct
directions. Thus $\cW_C$ is, near $[\ell]$, in the situation of Lemma~\ref{t:fold} with
$r=N-3$.
\end{lemma}

\begin{proof}
A general tangent line \(\ell=T_{p_0}C\) has contact of order two at \(p_0\), meets \(C\) transversely elsewhere, and avoids the singularities of \(C\) and \(\mathcal F\). It also lies outside \(\Delta(\operatorname{Leg}\mathcal F)\). Write \(C\) near \(p_0\) as \(y=h(x)\), with \(h(x)=ax^2+O(x^3)\) and \(a\ne0\). For the secant through the points of abscissae \(\sigma\pm s\), write \(y=mx+b\). Both \(m\) and \(b\) are holomorphic in \((\sigma,w)\), where \(w=s^2\). The divided difference gives \(m_\sigma(0)=2a\), and the intercept satisfies \(b_\sigma(0)=0\) and \(b_w(0)=a\). Thus \((\sigma,w)\) are coordinates on the dual plane. The diagonal \(w=0\) maps to \(D\), and the two algebraic branches have first integrals \(\sigma\pm s\) on the ordered cover. This gives the ordinary envelope fold.

The branch of \(\operatorname{Leg}(\mathcal F)\) attached to \(p_0\) is regular and has \(D\) as a leaf, since \(C\) is invariant. Its first integral can therefore be chosen in the form \(w\,a(\sigma,w)\) with \(a(0,0)\ne0\). The other branches correspond to distinct points of \(\ell\) different from \(p_0\). Indeed, a tangency of \(\ell\) with \(\mathcal F\) at another point of \(C\) would also be a tangency with \(C\). Their directions \(T_{[\ell]}p^\vee\) are consequently distinct and different from \(T_{[\ell]}D=T_{[\ell]}p_0^\vee\). Each of their first integrals can be normalized to restrict to \(\sigma\) on \(D\), as required in Lemma~\ref{t:fold}.
\end{proof}

\subsection[Monodromy of the Legendre web]{Monodromy of the Legendre web}\label{s:monodromy}

\begin{lemma}\label{l:monodromy}
Let $B$ be a connected Zariski open subset of $\check\PP^2$ over which
$\Leg(C)\boxtimes\Leg(\cF)$ is regular. The joint permutation monodromy
of $\pi_1(B)$ is the full product $S_\nu\times G$, where $G\subset S_k$ is the monodromy group of
$\Leg(\cF)$; moreover $G$ acts transitively on the $k$ Legendre branches.
\end{lemma}

\begin{proof}
The sectional monodromy of an irreducible plane curve in characteristic zero is the full
symmetric group \cite[Proposition~1.1]{Ka}. The geometric argument is this: let $\tilde C$ be the normalization of $C$.
Since two distinct points determine their secant line, the cover of ordered pairs of distinct
points of $\ell\cap C$ identifies with an open subset of $\tilde C\times\tilde C$. This open subset is
irreducible, so the action is doubly transitive, and a meridian around an ordinary tangent line
contributes a transposition, whose conjugates under a doubly transitive group give all
transpositions.

By hypothesis $C^\vee$ is not contained in $\Delta(\Leg\cF)$, so a meridian
around $D=C^\vee$ is unramified on the Legendre factor and acts as a pair $(\tau,1)$ with $\tau$ a transposition. Conjugating inside the joint group yields
$S_\nu\times\{1\}$. The second projection of the joint group is $G$, so multiplying any lift by a
suitable element of the first factor yields $\{1\}\times G$, and the two subgroups generate the
product. Finally the Gauss map of $\cF$ has irreducible source $\PP^2$ and generic degree $k$, so
its unramified cover is connected and $G$ is transitive.
\end{proof}

\subsection[Excluding curves of degree at least three]{Excluding curves of degree at least three}\label{s:proof-general}

Let $[\ell]$ be a general point of $D$. By Lemmas~\ref{t:fold} and~\ref{l:local-config},
maximal rank implies that the lifts of $\cL_1$, $\cL_2$ and $\cH_1$ to the fold
cover form a hexagonal $3$-web.
Since the cover is a local biholomorphism off the ramification divisor, this gives
\begin{equation}\label{e:K1}
  K\bigl(\cL_1\boxtimes\cL_2\boxtimes\cH_1\bigr)=0
\end{equation}
off $D$. Only this distinguished triple is used.

Label the branches $\cL_1,\dots,\cL_\nu$ and $\cH_1,\dots,\cH_k$. By Lemma~\ref{l:monodromy} the
unordered pair of algebraic branches and the Legendre index can be moved independently, so
analytic continuation of \eqref{e:K1} along a finite splitting cover gives
\begin{equation}\label{e:Kall}
  K\bigl(\cL_i\boxtimes\cL_j\boxtimes\cH_a\bigr)=0,\qquad i\neq j,\quad 1\le a\le k .
\end{equation}

\begin{lemma}\label{l:pole}
Let $U$ and $V$ be first integrals of two regular foliations on $(\CC^2,0)$, transverse to
$D=\{w=0\}$ and with distinct directions along $D$. On the double cover $w=s^2$ the $3$-web with
first integrals $\sigma+s$, $U$ and $V$ has a curvature pole of order two along $s=0$.
\end{lemma}

\begin{proof}
Normalize $U|_D=V|_D=\sigma$. The lifts are even in $s$, so $U=\sigma+a(\sigma)s^2+O(s^4)$ and
$V=\sigma+b(\sigma)s^2+O(s^4)$ with $b-a$ a unit; the two base directions become tangent after
lifting, because $dw=2s\,ds$. In the coordinates $x=\sigma+s$ and $y=U$ one has $x=y$ on the
ramification divisor and $V=y+c(y)(x-y)^2+O\bigl((x-y)^3\bigr)$ with $c=b-a$ a unit, whence
$V_x/V_y=(x-y)h(x,y)$ with $h$ a unit. Up to an overall sign the curvature is
\[
  \partial_x\partial_y\log\bigl(V_x/V_y\bigr)\,dx\wedge dy
  =\Bigl(\frac{1}{(x-y)^{2}}+\partial_x\partial_y\log h\Bigr)dx\wedge dy ,
\]
whose leading coefficient equals $1$, independently of $a$ and $b$.
\end{proof}

If $\nu\ge3$, there is a third algebraic branch $\cL_3$ at a general point of $D$.
Since $k\ge2$, there is also a second Legendre branch $\cH_2$.
By Lemma~\ref{l:local-config} they are regular, transverse to $D$ and have distinct
directions. Lemma~\ref{l:pole} therefore gives a curvature pole for the pullback of
$\cL_1\boxtimes\cL_3\boxtimes\cH_2$, contradicting~\eqref{e:Kall}.
Hence $\nu=2$, and $C$ is a smooth conic by irreducibility.


\subsection{Recovering the pencil of conics}\label{s:conic-rigidity}

Choose affine coordinates in which $C=\{y=x^2\}$. A general line $\ell=\{y=px-q\}$
meets $C$ at $(u,u^2)$ and $(v,v^2)$, so $p=u+v$ and $q=uv$. On the ordered double
cover with coordinates $(u,v)$, the pullback of $\Leg(C)$ is $\cW(u,v)$ and the
ramification divisor is the diagonal $u=v$. A tangency of $\ell$ with $\cF$ at abscissa
$\xi$ determines the direction $dq=\xi\,dp$, so the corresponding lifted branch has slope
\begin{equation}\label{e:conic-slope}
 z=\frac{dv}{du}=\frac{\xi-v}{u-\xi}.
\end{equation}

Since $\Leg(C\,\cF)$ has maximal rank, Lemmas~\ref{t:fold} and~\ref{l:local-config}
give an anti-invariant abelian relation for $\cW(u,v)$ and the lift of the branch
$\cH_1$ having $D$ as a leaf. The deck involution interchanges $u$ and $v$, so the
relation takes the form
\[
 h(u)\,du-h(v)\,dv+\eta=0,
\]
where $\eta$ defines the lifted branch and $h$ is holomorphic and nonvanishing near
a general parameter $t$ on $C$. Consequently, the slope of this branch is
\begin{equation}\label{e:conic-z1}
 z_1=\frac{h(u)}{h(v)}.
\end{equation}

\emph{Bounding the order by monodromy.}
Let $z_1,\ldots,z_k$ be the slopes of the lifted Legendre branches in the coordinates
$(u,v)$. Since $\Leg(\cF)$ is globally defined by a polynomial differential equation, the monic
polynomial
\[
 P(u,v,Z)=\prod_{j=1}^k (Z-z_j)
\]
has coefficients in $\CC(u,v)$. These coefficients are holomorphic near a general
point $(t,t)$ of the diagonal. Indeed, $z_1(t,t)=1$ by~\eqref{e:conic-z1}, while
for $j\ne1$ the tangency abscissa $\xi_j$ is holomorphic and differs from $t$ there
by Lemma~\ref{l:local-config}. Thus~\eqref{e:conic-slope} gives $z_j(t,t)=-1$, and
\[
 P(t,t,Z)=(Z-1)(Z+1)^{k-1}.
\]

Fixing a general $v=v_0$ in $P(u,v,h(u)/h(v))=0$ shows that $h$ is algebraic.
Let $h_i$ be any branch of $h$ near a general $t$. Continuing the identity in $u$
alone, with $v$ fixed, gives
\[
 P\bigl(u,v,h_i(u)/h(v)\bigr)=0.
\]
Choose the loop in $u$ to avoid the poles for $v=v_0$. By compactness it still avoids
them for $v$ near $v_0$. Evaluating the resulting identity at $u=v=t$ gives
$h_i(t)/h(t)\in\{1,-1\}$.
Thus all branches of $h^2$ coincide, so $H=h^2\in\CC(t)$.

By Lemma~\ref{l:monodromy}, loops preserving the order of $u,v$ act transitively
on the Legendre branches. Continuing $z_1^2=H(u)/H(v)$ along these loops yields
\[
 z_j^2=H(u)/H(v)\qquad (1\le j\le k).
\]
The slopes are generically distinct, so $k\le2$. Since $k\ge2$ by assumption, we have
$k=2$ and
\begin{equation}\label{e:conic-z2}
 z_2=-z_1 .
\end{equation}

\emph{Reconstructing the pencil by harmonic division.}
By~\eqref{e:conic-slope}, $z$ is a projective coordinate on $\ell$ taking the two points
of $\ell\cap C$ to $0$ and $\infty$. Thus~\eqref{e:conic-z2} says that the two points
of tangency of $\ell$ with $\cF$ divide $\ell\cap C$ harmonically.

Let $E$ be the homogenization of $y-x^2$, and let $\Omega$ be a homogeneous
$1$-form with coprime cubic coefficients defining $\cF$. Along $C$, invariance makes
$\Omega$ proportional to $dE$ as ambient covectors. Since $dE$ never vanishes on the
punctured cone over $C$, the proportionality factor is a section of $\mathcal O_C(2)$
and hence extends to a quadratic form $Q$ on $\PP^2$. It follows that
\[
 \Omega=Q\,dE-E\,dQ+E\theta,
\]
where $\theta$ has linear coefficients and satisfies the Euler condition, as do
$\Omega$ and $Q\,dE-E\,dQ$.

On a general line $\ell$, choose homogeneous coordinates $[S_0:S_1]$ with $z=S_1/S_0$.
Then $E|_\ell=\kappa S_0S_1$ with $\kappa\ne0$, and the Euler condition gives
$\theta|_\ell=c_\ell(S_0\,dS_1-S_1\,dS_0)$. Writing $Q|_\ell=az^2+bz+c$ in the chart $S_0=1$, we obtain
\[
 \Omega|_\ell=\kappa\bigl(c+c_\ell z-az^2\bigr)\,dz.
\]
Its zeros are opposite, so $c_\ell=0$. Hence $\theta$ restricts to zero on every general
line. Since $\theta=a_1\alpha+a_2\beta+a_3\gamma$ with constant $a_i$, and
such a form vanishes on $\ell$ only when $[a_1:a_2:a_3]\in\ell$, we get $\theta=0$. Thus $Q/E$ is a first integral of $\cF$,
and the pencil generated by $E$ and $Q$ contains $C$.
This proves (c) and completes the proof of Theorem~C.\qed

\section*{Declaration of generative AI and AI-assisted technologies in the writing process}
During the preparation of this work the authors used Claude (Claude Opus 5.5, Anthropic) and ChatGPT (Astra 6.2) in order
to edit the manuscript, search the literature, carry out computer verifications, and help find and simplify some arguments. After
using these tools, the authors reviewed and edited the content as needed and take full
responsibility for the content of the publication. In particular, all mathematical statements and proofs were checked by the authors.

\end{document}